\documentclass[12pt]{amsart}
\usepackage[T1]{fontenc}
\usepackage{lmodern,amssymb,mathtools,microtype,mathrsfs}
\usepackage[letterpaper,margin=1.07in]{geometry}
\usepackage{tikz,placeins,needspace}
\usepackage[colorlinks=true,allcolors=blue]{hyperref}
\hypersetup{pdftitle={Generic finiteness of planar central configurations in the Newtonian N-body problem},
  linktoc=all,bookmarksnumbered=true,bookmarksopen=true,bookmarksopenlevel=1}
\newtheorem{theorem}{Theorem}
\newtheorem{corollary}[theorem]{Corollary}
\newtheorem{lemma}[theorem]{Lemma}
\newtheorem{proposition}[theorem]{Proposition}
\theoremstyle{remark}
\newtheorem*{remark}{Remark}
\newcommand{\Q}{\mathbb Q}
\newcommand{\C}{\mathbb C}
\newcommand{\Z}{\mathbb Z}
\newcommand{\A}{\mathbb A}
\newcommand{\res}{\operatorname{res}}
\newcommand{\ord}{\operatorname{ord}}
\newcommand{\Spec}{\operatorname{Spec}}
\newcommand{\Frac}{\operatorname{Frac}}
\newif\ifshowappendices
\showappendicesfalse 
\title[Generic finiteness of planar central configurations]{Generic finiteness of planar central configurations in the Newtonian $N$-body problem}
\author{Kefeng Liu}
\address[Kefeng Liu]{Mathematical Sciences Research Center, Chongqing University of Technology, Chongqing, 400054, China}
\email{kefengliu@cqut.edu.cn}
\author{Yangshanshan Liu}
\address[Yangshanshan Liu]{Mathematical Sciences Research Center, Chongqing University of Technology, Chongqing, 400054, China}
\email{lyss6133@cqut.edu.cn}
\date{\today}
\makeatletter
\@ifundefined{subjclassname@2020}{\@namedef{subjclassname@2020}{\textup{2020} Mathematics Subject Classification}}{}
\renewcommand{\l@subsection}{\@tocline{2}{0pt}{\dimexpr1pc+\csname r@tocindent1\endcsname\relax}{}{}}
\makeatother
\hypersetup{pdfauthor={Kefeng Liu and Yangshanshan Liu}}
\begin{document}
\begin{abstract}
For every $N\ge2$, there is a nonzero polynomial $P_N$ such that the Newtonian $N$-body problem has only finitely many planar central configurations up to similarity whenever the masses are positive and $P_N(m_1,\ldots,m_N)\neq0$. For $N\ge3$, finiteness remains generic on every hyperplane in mass space that passes through the origin and contains a point with all $m_i>0$. We choose a single homogeneous $P_N$ over $\Q$ that does not vanish identically on any such hyperplane or after any two masses are fixed at positive values. For $N\ge3$, we work at the generic point of the full mass space and of each such hyperplane. If the normalized complex equations had infinitely many solutions there, their solution set would contain an algebraic curve. At a boundary point where a distance vanishes, we use a lexicographic valuation on the masses to compare leading coefficients and derive a contradiction from the force equations.
\end{abstract}
\maketitle

\tableofcontents
\newpage

\section{Introduction}\label{sec:mass}

Consider $N\ge2$ bodies moving in the plane with positive masses $m_1,\ldots,m_N$. With the gravitational constant set to one, their positions $q_i(t)\in\mathbb R^2$ satisfy Newton's equations
\[
 \ddot q_i=\sum_{j\ne i}m_j\,\frac{q_j-q_i}{|q_j-q_i|^3},
 \qquad 1\le i\le N.
\]
We consider only configurations in which the positions are pairwise distinct. Let $m=(m_1,\ldots,m_N)$ and write
\[
 m_0=\sum_{i=1}^N m_i,\qquad c=\frac{1}{m_0}\sum_{i=1}^N m_iq_i
\]
for the total mass and the centre of mass. A configuration is \emph{central} if the gravitational acceleration of each body is $-\lambda(q_i-c)$ for the same $\lambda\in\mathbb R\backslash\{0\}$. Equivalently,
\begin{equation}\label{eq:newton}
 \sum_{j\ne i}m_j\,\frac{q_i-q_j}{|q_i-q_j|^3}
       =\lambda(q_i-c),\qquad 1\le i\le N.
\end{equation}

We count labelled planar central configurations up to orientation-preserving similarity (translation, rotation and positive dilation). The \emph{Chazy--Wintner--Smale conjecture} asserts that this number is finite for every $N\ge2$ and every choice of positive masses. Chazy \cite{Chazy} deduced finiteness from a nondegeneracy assumption. Wintner \cite{Wintner} conjectured finiteness without this assumption. Smale \cite{Smale} posed the planar question in terms of relative equilibria.

For $N$ arbitrary positive masses, Moulton proved that there are $N!/2$ collinear central configurations up to similarity, one for each ordering of the bodies modulo reversal \cite{Moulton}. Moeckel proved generic finiteness for Dziobek configurations, whose affine span has dimension $N-2$ \cite{Moeckel}. In the spatial five-body case, Hampton and Jensen \cite{HJ} proved finiteness outside an explicit algebraic subset of the mass space. In the plane, Hampton and Moeckel proved finiteness for all positive masses in the four-body problem \cite{HM}. For five bodies, Albouy and Kaloshin \cite{AK} state that there are only finitely many normalized complex solutions outside an algebraic set of codimension two in the space of positive masses.

Jensen and Leykin \cite{JL} conjectured that over any field of characteristic zero, generic masses admit only finitely many normalized central configurations. They proved the five-body case by tropical methods. As a step toward proving generic finiteness for the planar six-body problem, Chang and Chen \cite{ChangChenI,ChangChenII} developed an algorithmic version of the Albouy--Kaloshin method \cite{AK}. Recent preprints study finiteness for physical five-body configurations with arbitrary positive masses in the plane \cite{ChenTongFive,LiuLiuPlanar,Tomar} and in affine dimension three \cite{LiuLiu26}, while Chen and Tong \cite{ChenTongSix} report generic finiteness for physical planar six-body configurations.

We prove generic finiteness in the plane for every $N\ge2$. Our result includes all solutions of the normalized complex equations, in which each distance may take either sign. A nonzero polynomial in the masses may vanish identically on a hyperplane, so generic finiteness alone need not give any information there. For $N\ge3$ we prove that finiteness remains generic on every hyperplane through the origin that contains a positive mass vector.

For example, consider six bodies with $m_5=m_6$. Dias and Pan proved generic finiteness on this hyperplane for cross configurations, with four bodies on an axis of symmetry \cite{DiasPan}. Our result requires no symmetry. Even if we fix $m_5=m_6=1$, finiteness holds for a generic choice of the other four positive masses.

Section~\ref{subsec:distances} relates our coordinate equations to the distance equations of Jensen and Leykin. Over any field of characteristic zero, if each mass is nonzero, every solution with nonzero distances admits a planar realization over the algebraic closure. When the total mass is also nonzero, a change of scale transfers our finiteness results to that system.

To normalize \eqref{eq:newton}, take the scalar product of each equation with $m_i(q_i-c)$ and sum over $i$. Combining the two terms for each pair gives
\[
 \lambda\sum_i m_i|q_i-c|^2
    =\sum_{i<j}\frac{m_im_j}{|q_i-q_j|}>0 .
\]
Thus $\lambda>0$, and rigid rotation about the centre of mass with angular speed $\sqrt{\lambda}$ gives a relative equilibrium.

A dilation by $t>0$ multiplies the acceleration by $t^{-2}$ and the displacement from the centre by $t$. Hence replacing $q_i$ by $\lambda^{1/3}(q_i-c)$ sets $c=0$ and $\lambda=1$.

Write the new positions as $q_i=(x_i,y_i)$ and set $z_i=x_i+\mathrm i y_i$, $w_i=x_i-\mathrm i y_i$. Write $z=(z_1,\ldots,z_N)$, $w=(w_1,\ldots,w_N)$ and $z_{ij}=z_i-z_j$, and use the same convention for $w,x,y$ and $q$. On the physical configurations, $r_{ij}=|q_{ij}|$ satisfies $r_{ij}^2=z_{ij}w_{ij}$.

To complexify, treat $z$ and $w$ as independent coordinates and allow either square root for each distance. With $r=(r_{ij})_{i<j}$, the normalized equations are
\begin{gather}
 r_{ij}^2=z_{ij}w_{ij},\qquad r_{ji}=r_{ij}\ne0
 \quad (i\ne j),\label{eq:metric}\\
 \begin{alignedat}{2}
 \sum_k m_k z_k&=0,&\qquad
 z_i&=\sum_{j\ne i}m_j\,\frac{z_{ij}}{r_{ij}^3},\\
 \sum_k m_k w_k&=0,&\qquad
 w_i&=\sum_{j\ne i}m_j\,\frac{w_{ij}}{r_{ij}^3},\\
 z_{21}&=w_{21}=r_{12},&\qquad&\text{(rotation normalization)}.
 \end{alignedat}\label{eq:force}
\end{gather}
We call the $r_{ij}$ \emph{signed mutual distances}. Their signs enter the force equations through $r_{ij}^3$. The physical solutions satisfy $w_i=\overline{z_i}$ and $r_{ij}>0$ for all pairs. For some positive masses the signed equations have an entire curve of solutions with no physical point. We give the \hyperref[ex:roberts]{modified Roberts family} of Albouy and Kaloshin \cite{AK} after the proof of Proposition~\ref{prop:units}.

To see why the last row of \eqref{eq:force} fixes the rotation, observe that $(z,w,r)\mapsto(tz,t^{-1}w,r)$, $t\ne0$, preserves \eqref{eq:metric} and the first two rows of \eqref{eq:force}. Since $z_{21}w_{21}=r_{12}^2\ne0$, the unique choice giving $tz_{21}=r_{12}$ is $t=r_{12}/z_{21}$. It also gives $t^{-1}w_{21}=z_{21}w_{21}/r_{12}=r_{12}$. On the physical solutions $|t|=1$, so this transformation is a rotation. Each physical similarity class therefore has exactly one representative in this normalization.

We use $\A^N_{\Q}$ as the ambient mass space. For a field $K$ containing $\Q$ and $f\in K[m_1,\ldots,m_N]$, write $\mathcal D(f)_K$ for the principal open set $f\ne0$ in $\A^N_K$. We omit the subscript when $K=\Q$. For $f$ over $\Q$ the subscript $K$ denotes base change to $K$. For every extension $L/K$,
\[
 \mathcal D(f)_K(L)=\{m\in L^N\mid f(m)\ne0\}.
\]
Set $\mathfrak m=m_0\prod_{i=1}^N m_i$. On $\mathcal D(\mathfrak m)$ the individual masses and their sum are all nonzero.

Let $\Omega$ be an algebraically closed extension of $\Q$ and fix $m\in\mathcal D(\mathfrak m)(\Omega)$. Denote by $\mathcal C_m$ the affine $\Omega$-scheme defined by \eqref{eq:metric}--\eqref{eq:force} with all distances inverted. We call it the \emph{geometric fibre} at $m$. Its $\Omega$-points are the normalized signed solutions. Finiteness of this fibre means that its coordinate algebra has finite dimension over $\Omega$. For an affine scheme of finite type over $\Omega$ this is equivalent to having only finitely many points over $\Omega$ (see Section~\ref{subsec:family}).

For $N\ge3$, let $\ell=(\ell_1,\ldots,\ell_N)\in\mathbb R^N$ satisfy $\min_i\ell_i<0<\max_i\ell_i$. Over the field $\Q(\ell_1,\ldots,\ell_N)$ generated by its coefficients, define the mass hyperplane
\[
 \mathcal H=\Bigl\{m\in\A^N_{\Q(\ell_1,\ldots,\ell_N)}\ \Bigm|
                 \sum_{i=1}^N\ell_i m_i=0\Bigr\}.
\]
We call such a hyperplane \emph{allowed}. A positive mass vector can satisfy the equation only if the coefficients have both signs. Conversely, give the masses with positive coefficients one common positive value and those with negative coefficients another, choosing their ratio so that the two sums cancel. The remaining masses may take any positive values.

We seek open sets on which all geometric fibres are finite, over $\Q$ for the full mass space and over $\Q(\ell_1,\ldots,\ell_N)$ for each allowed hyperplane.

\Needspace{5\baselineskip}
\begin{theorem}\label{thm:main}
The following assertions hold for the normalized planar equations.
\begin{enumerate}
\item For every $N\ge2$ there is a nonzero polynomial $P_N\in\Q[m_1,\ldots,m_N]$ such that $\mathcal C_m$ is finite for every algebraically closed extension $\Omega/\Q$ and every $m\in\mathcal D(\mathfrak m P_N)(\Omega)$.
\item For every allowed mass hyperplane $\mathcal H$ with $N\ge3$, there is a nonempty relative Zariski open subset $V_{\mathcal H}\subseteq\mathcal H\cap \mathcal D(\mathfrak m)_{\Q(\ell_1,\ldots,\ell_N)}$ such that $\mathcal C_m$ is finite for every algebraically closed extension $\Omega/\Q(\ell_1,\ldots,\ell_N)$ and every $m\in V_{\mathcal H}(\Omega)$.
\end{enumerate}
At each positive real mass vector in either open set there are only finitely many physical central configurations up to translation, rotation and positive dilation.
\end{theorem}

For $N\ge3$, the open set in part~(1) can miss an allowed hyperplane only if its defining linear form divides $P_N$ over $\mathbb R$, since $\mathfrak m$ is nonzero at every positive point. There are only finitely many such factors up to scaling. Part~(2) covers these hyperplanes as well. Corollary~\ref{cor:common} gives a single homogeneous $P_N$ that remains nonzero on restriction to each allowed hyperplane and after fixing any two positive masses.

Section~\ref{sec:force} explains how finiteness at the generic point extends to a nonempty open set. Section~\ref{sec:proof} treats two bodies directly and gives a single proof for all $N\ge3$.

By Section~\ref{sec:force}, an infinite fibre contains a curve on which some distance varies. On its smooth projective model we choose a point where some distance vanishes and $r_{12}$ has no pole. Both force equations use the same weights for pairs of bodies and for each body paired with the centre of mass. We first compare the orders of these weights at this point. For equal orders we compare leading coefficients using a valuation with one entry for each $m_j$, $j\ge3$.

In Section~\ref{sec:proof}, Lemma~\ref{lem:cuts} groups the weights of minimum valuation according to the valuations of the $z$- and $w$-differences separately. Each weight links two groups, and cancellation in each group puts each link on a simple cycle. Lemma~\ref{lem:prune} shows that every such cycle contains the pairs joining bodies $1$ and $2$ to the centre of mass. For a cycle involving only pairs of bodies, let $j$ be its least label greater than $2$. We find two pairs sharing $j$ whose coordinate differences have equal valuations in both columns through the entry for $m_j$. The valuation inequality then gives a weight of still smaller valuation on the third side of the triangle, a contradiction. Since $r_{12}$ has no pole, the two pairs with the centre link the same groups and form the whole cycle. The finer balances of Lemma~\ref{lem:cuts} now force $m_1+m_2$ to have positive valuation, contrary to our choice. This proves Proposition~\ref{prop:units}. Applying it at each generic point and localizing proves Theorem~\ref{thm:main} for $N\ge3$. Corollary~\ref{cor:common} gives one polynomial for both parts, and fixing two masses gives Corollary~\ref{cor:prescribed}.

\Needspace{12\baselineskip}
\section{Algebraic and valuation preliminaries}\label{sec:force}
To obtain the open sets in Theorem~\ref{thm:main}, it suffices to prove finiteness at the generic point of each mass space. After proving this reduction we turn to a fixed mass vector and show how an infinite fibre would give a curve on which to compare the terms in the force equations.

\subsection{Mass projection, fibres and localization}
\label{subsec:family}\label{subsec:localization}

Let $\mathcal C_N$ be the affine scheme defined by \eqref{eq:metric}--\eqref{eq:force} over $\mathcal D(\mathfrak m)$, with all $r_{ij}$ inverted. For an algebraically closed extension $\Omega/\Q$ and $m\in\mathcal D(\mathfrak m)(\Omega)$, evaluation at $m$ defines a ring map $\Q[m_1,\ldots,m_N][1/\mathfrak m]\to\Omega$. The corresponding geometric point is $\widetilde m\colon\Spec\Omega\to\mathcal D(\mathfrak m)$ \cite[Ch.~II, \S2]{Hartshorne}. The mass projection and its fibre at $\widetilde m$ are
\[
 \begin{gathered}
 \pi_N\colon\mathcal C_N\longrightarrow\mathcal D(\mathfrak m),
     \qquad (m,z,w,r)\longmapsto m,\\
 \mathcal C_m=\mathcal C_N\times_{\mathcal D(\mathfrak m),\,\widetilde m}
       \Spec\Omega .
 \end{gathered}
\]
On coordinate rings, this base change substitutes the fixed masses into the equations. Thus $\mathcal C_m(\Omega)$ consists of the normalized triples $(z,w,r)$ for those masses.

We will use the equivalence between finiteness and the absence of positive-dimensional components. The coordinate algebra is finitely generated over $\Omega$, hence Noetherian. If it is nonzero and has dimension zero, it is Artinian, with a finite composition series whose factors are residue fields. Each such field is $\Omega$ by the Nullstellensatz, so the algebra is finite-dimensional. Conversely, a finite-dimensional algebra is Artinian and has only finitely many maximal ideals. Finally, closed points are dense in every closed subset by the Nullstellensatz. Hence finitely many $\Omega$-points cannot be dense in a positive-dimensional component. The zero algebra corresponds to the empty fibre and is finite as well.

\subsubsection*{From the generic point to an open set}
Let $R$ be the coordinate ring of an integral affine mass space $\Spec R$ mapping to $\mathcal D(\mathfrak m)$. The images of the mass coordinates under $R\hookrightarrow\Frac R$ give the generic mass vector. Over $\Spec R$ the normalized equations define an affine scheme $\Spec A$, where $A$ is the finitely generated $R$-algebra on the $z_i,w_i,r_{ij},r_{ij}^{-1}$ with the relations \eqref{eq:metric}--\eqref{eq:force}. Suppose the geometric generic fibre is finite, that is,
\[
 (A\otimes_R \Frac R)\otimes_{\Frac R}\overline{\Frac R}
 \quad\text{is finite-dimensional over }\overline{\Frac R}.
\]
Then $A\otimes_R \Frac R$ is finite-dimensional over $\Frac R$, since a basis remains a basis under extension of scalars. We claim that there is a nonzero $g\in R$ such that $A_g$ is finite as a module over $R_g$.

If $A\otimes_R \Frac R=0$, then $1\in A$ becomes zero after inverting $R\setminus\{0\}$. Some nonzero $g\in R$ therefore kills $1$, and $A_g=0$. Otherwise choose finitely many algebra generators $s_i$ of $A$ over $R$. The powers of each $s_i$ in the finite-dimensional $\Frac R$-algebra are linearly dependent. Dividing by the leading coefficient gives a monic polynomial $F_i\in(\Frac R)[T]$ annihilating the image of $s_i$.

Choose $0\ne g\in R$ clearing the denominators of the $F_i$. Each $F_i(s_i)\in A_g$ vanishes in $A\otimes_R\Frac R$, so it is killed in $A_g$ by a nonzero element of $R$. Multiply $g$ by these finitely many elements. The monic relations $F_i(s_i)=0$ now hold in $A_g$, so successive reduction of powers shows that the finitely many monomials
\[
 \prod_i s_i^{n_i},\qquad 0\le n_i<\deg F_i,
\]
span $A_g$ over $R_g$.

The principal open $\Spec R_g$ of $\Spec R$ is nonempty because $R$ is a domain and $g\ne0$. Every geometric point of this open gives a map $R_g\to\Omega$ to an algebraically closed field. The images of a finite set of module generators span $A_g\otimes_{R_g}\Omega$ over $\Omega$. Thus \emph{every} geometric fibre on $\Spec R_g$ is finite, over any such $\Omega$.

\begin{remark}[The five-body case]
For $N=5$, the conclusion stated by Albouy and Kaloshin in \cite[Theorem~6]{AK} would also imply Theorem~\ref{thm:main}(2). Their normalization \cite[Definition~2]{AK} uses inverse distances $1/r_{ij}$ and imposes $y_{21}=0$. A half-turn interchanges the two choices $x_2-x_1=\pm r_{12}$, and our normalization selects $x_2-x_1=r_{12}$.

The exceptional set in their statement has dimension at most three, whereas each allowed hyperplane has dimension four. The positive points of the hyperplane outside that set are therefore Zariski dense in it. On the part of the hyperplane where $\mathfrak m\ne0$, the mass projection is of finite presentation with bounded fibre dimensions. Hence the locus of positive-dimensional fibres is constructible \cite[\href{https://stacks.math.columbia.edu/tag/05F9}{Tags~05F9} and \href{https://stacks.math.columbia.edu/tag/054C}{054C}]{Stacks}. If this locus were dense, it would contain a nonempty relative open set and thus a positive point outside the exceptional set, a contradiction. The complement of its closure would give the required open set. Our proof of Theorem~\ref{thm:main} is independent of this five-body result and its diagram analysis.
\end{remark}

\subsection{Solution curves and varying distances}\label{subsec:curve-valuation}
Let $K$ be a field of characteristic zero and fix $m\in\mathcal D(\mathfrak m)(K)$. We study its geometric fibre over $\overline K$. The masses remain constant along any curve in the fibre, even when $K$ is itself a function field of mass parameters.

If $\dim\mathcal C_m=d>0$, then the fibre contains an integral closed curve. By the definition of dimension, we can choose a chain of irreducible closed subsets
\[
 Z_0\subsetneq Z_1\subsetneq\cdots\subsetneq Z_d
       \subseteq\mathcal C_m.
\]
The first inclusion gives $\dim Z_1\ge1$. A chain of length at least two in $Z_1$ would give a chain of length greater than $d$ after appending $Z_2,\ldots,Z_d$. Thus $Z_1$ has dimension one. Its reduced induced structure gives an integral closed curve $Y\subseteq\mathcal C_m$ \cite[\href{https://stacks.math.columbia.edu/tag/01J3}{Tag~01J3}]{Stacks}.

\subsubsection*{A distance must vary}
Write $\overline K^\ast=\overline K\setminus\{0\}$. For fixed masses, consider the projection $\rho_m\colon\mathcal C_m(\overline K)\to(\overline K^\ast)^{\binom N2}$ given by $(z,w,r)\mapsto r$. We show that each distance vector $r$ has at most two preimages. Choose $\mathrm i\in \overline K$ with $\mathrm i^2=-1$ and write $x_i=(z_i+w_i)/2$, $y_i=(z_i-w_i)/(2\mathrm i)$. The rotation condition gives $x_{21}=r_{12}$ and $y_{21}=0$. For $i\ge3$ the squared distances to bodies $1$ and $2$ give
\[
 x_{i1}^2+y_{i1}^2=r_{1i}^2,\qquad
 (x_{i1}-r_{12})^2+y_{i1}^2=r_{2i}^2.
\]
Subtracting and using $r_{12}\ne0$ yields
\[
 x_{i1}=\frac{r_{12}^2+r_{1i}^2-r_{2i}^2}{2r_{12}},
 \qquad y_{i1}^2=r_{1i}^2-x_{i1}^2.
\]
Thus $r$ determines every $x_{i1}$ and every $y_{i1}^2$. It also determines the products
\[
 y_{i1}y_{j1}=\frac{r_{1i}^2+r_{1j}^2-r_{ij}^2}{2}-x_{i1}x_{j1}
 \qquad(3\le i<j\le N).
\]
If some $y_{i1}^2$ is nonzero, choosing either square root for $y_{i1}$ determines all the other $y_{j1}$. If all the squares vanish, every $y_{i1}$ is zero. The centre conditions then give $x_1=-\sum_i m_i x_{i1}/m_0$ and $y_1=-\sum_i m_i y_{i1}/m_0$. Hence $\rho_m^{-1}(r)$ contains at most two geometric points, interchanged by reflection when there are two. If all distances were constant on $Y$, its infinitely many $\overline K$-points would lie in one such fibre. Thus some $r_{ij}$ is nonconstant on $Y$.

\subsubsection*{A complete curve}
Since $Y$ is a curve of solutions, the coordinates $z_i,w_i,r_{ij}$ are regular functions on $Y$. Embed $Y$ in affine space using these coordinates and the inverses of the distances. Let $X$ be the normalization of the projective closure $\overline Y$. The map $X\to\overline Y$ is finite and birational, and $X$ is projective \cite[\href{https://stacks.math.columbia.edu/tag/0BXR}{Tags~0BXR(4)} and \href{https://stacks.math.columbia.edu/tag/0GK4}{0GK4}]{Stacks}. Since $X$ is a normal curve, its local ring at each closed point is a discrete valuation ring. As $\overline K$ is perfect, $X$ is smooth over $\overline K$ \cite[\href{https://stacks.math.columbia.edu/tag/0B8Y}{Tag~0B8Y(1)--(3), (6)}]{Stacks}. Birationality identifies the function fields of $X$ and $Y$. Write
\[
 \mathscr F=\overline K(X)=\overline K(Y),\qquad
 \mathscr F^\ast=\mathscr F\setminus\{0\}.
\]
A nonconstant distance in $\mathscr F$ defines a morphism $X\to\mathbb P^1_{\overline K}$. Away from its poles we use the distance itself as affine coordinate. At a pole the reciprocal is regular and vanishes, giving the image point at infinity. Since $X$ is projective and irreducible, the image is closed and irreducible. The distance is nonconstant, so the image cannot be a single point. It must therefore be all of $\mathbb P^1_{\overline K}$. In particular, the distance has a zero on $X$. Every such zero lies over $\overline Y\setminus Y$, since the distance is a unit on $Y$.

\subsection{Valuations and residues}\label{subsec:valuations}
We use additive valuations on fields. A valuation takes nonzero elements to a totally ordered abelian group $\Gamma$ and satisfies $v(fg)=v(f)+v(g)$ and $v(f+g)\ge\min\{v(f),v(g)\}$. We write $0_\Gamma$ for the zero of the group and set $v(0)=+\infty$, greater than every element of $\Gamma$. If $v(f)<v(g)$, the inequality applied also to $f=(f+g)-g$ gives $v(f+g)=v(f)$.

\subsubsection*{A valuation on a rational function field}
Jensen and Leykin \cite[\S\S2.2 and 4.1--4.3]{JL} chose valuations of the masses to compute the tropical prevariety of their distance equations. This gave generic finiteness for five bodies. Their computations for five bodies with two pairs of equal masses and for six bodies were inconclusive. Here the masses are constant along a curve of solutions. We use a valuation on them to compare leading coefficients in the two coordinate equations.

For $N\ge3$ let $F$ be a coefficient field and let $T_3,\ldots,T_N$ be algebraically independent over $F$. Order $\Z^{N-2}$ lexicographically with coordinates indexed by $3,\ldots,N$, and write $e_j$ for the corresponding standard basis vectors. On nonzero polynomials put
\[
 \nu\!\left(\sum_{\alpha}c_\alpha T^\alpha\right)
     =\min_{\mathrm{lex}}\{\alpha\mid c_\alpha\ne0\},\qquad
 T^\alpha=\prod_{j=3}^N T_j^{\alpha_j}.
\]
The least term of a product is the product of the least terms, since increasing either exponent vector strictly increases their sum in lexicographic order. In a sum, cancellation can only raise the least exponent. These two facts give the valuation laws and allow the well-defined extension $\nu(f/g)=\nu(f)-\nu(g)$ to $F(T_3,\ldots,T_N)^\ast$. It is trivial on $F^\ast$ and sends $T_j$ to $e_j>0$. Consequently a polynomial in the $T_j$ with a nonzero constant term has value zero.

\subsubsection*{Refining the order at a point}
For now take any $P\in X(\overline K)$. Section~\ref{subsec:choice} will specify which zero to use. Write $v_0=\ord_P$, with $v_0(0)=+\infty$, and choose a local parameter $s$ at $P$. The local ring is a discrete valuation ring, so each $f\in\mathscr F^\ast$ has a unique expression $f=s^n u$ with $n=v_0(f)\in\Z$ and $u$ regular at $P$ with $u(P)\ne0$.

Let $\nu$ be an additive valuation of $K$. Chevalley's theorem \cite[\S3.1, Theorem~3.1.1]{EP} implies that $\nu$ extends to $\overline K$. Choose such an extension $\widetilde\nu$ and identify the value group of $\nu$ with its image in the value group of $\widetilde\nu$. Put $\Gamma_m=\widetilde\nu(\overline K^\ast)$ and give $\Gamma=\Z\times\Gamma_m$ the lexicographic order. Define
\[
 \begin{aligned}
 v\colon\mathscr F&\longrightarrow\Gamma\cup\{+\infty\},\\
 0&\longmapsto+\infty,\\
 f=s^nu&\longmapsto\bigl(n,\widetilde\nu(u(P))\bigr).
 \end{aligned}
\]
Here $+\infty$ is greater than every value in $\Gamma$ and absorbs addition. The \emph{primary component} of $v(f)$ is $v_0(f)$. For a nonzero constant $f_0\in K$ we have $v_0(f_0)=0$ and $u(P)=f_0$. In particular,
\[
 v(f_0)=(0,\nu(f_0)),\qquad v(m_i)=(0,\nu(m_i)).
\]
Thus primary components ignore the differences between the mass values, which remain visible in the other coordinates.

Orders add on products and leading coefficients multiply. In a sum, the term of smaller order determines the leading term when the orders differ. At equal orders the two leading coefficients either cancel, increasing the order, or have a nonzero sum whose $\widetilde\nu$-value is at least the smaller of their values. This proves
\[
 v(fg)=v(f)+v(g),\qquad v(f+g)\ge\min\{v(f),v(g)\}.
\]
The whole group $\Gamma$ occurs because $v(s^n f_0)=(n,\widetilde\nu(f_0))$ for every $n\in\Z$ and $f_0\in\overline K^\ast$.

\begin{remark}
If $\overline K$ embeds in $\C$, then $X_{\C}$ is irreducible since $\overline K$ is algebraically closed \cite[\href{https://stacks.math.columbia.edu/tag/038I}{Tag~038I}]{Stacks}. Its analytification is a compact connected Riemann surface \cite[App.~B, \S1]{Hartshorne}. In this setting $n$ is the lowest exponent in the Laurent expansion of $f$ at $P$. The function fields of the full mass space and of each allowed hyperplane are finitely generated over $\Q$, so their algebraic closures admit such embeddings. The construction of $v$ takes place on $X$ over $\overline K$, so that $u(P)$ lies in the domain of $\widetilde\nu$.
\end{remark}

\subsubsection*{Residues}
For an additive valuation $v$ on $\mathscr F$, the valuation ring, its maximal ideal and the residue map are
\[
 \begin{gathered}
 \mathcal O_v=\{f\in\mathscr F\mid v(f)\ge0_\Gamma\},\qquad
 \mathfrak m_v=\{f\in\mathscr F\mid v(f)>0_\Gamma\},\\
 \res_v\colon\mathcal O_v\twoheadrightarrow
    \kappa_v=\mathcal O_v/\mathfrak m_v,\qquad f\longmapsto f+\mathfrak m_v .
 \end{gathered}
\]
Two elements of $\mathcal O_v$ have the same residue precisely when their difference has positive value. In particular, the elements of value $0_\Gamma$ are exactly the units and have nonzero residue. For $v_0=\ord_P$ the residue is evaluation at $P$. For the composite valuation every $f\in\mathcal O_v$ is regular at $P$ and $f(P)\in\mathcal O_{\widetilde\nu}$. The map $f\mapsto\res_{\widetilde\nu}(f(P))$ is onto by considering constants, and its kernel is $\mathfrak m_v$. Thus it realizes $\res_v$ with $\kappa_v$ identified with $\kappa_{\widetilde\nu}$. For the monomial valuation above, each $T_j$ has positive value and reduces to zero. The residue of a polynomial in the $T_j$ is therefore its constant term, with $F$ embedded in the residue field.

\subsection{Edge weights, site balances and depths}\label{subsec:sites}
We next express the two force equations as sums over the same set of pairs. Adjoin a vertex $0$ at the centre of mass, with $z_0=w_0=0$, and put $I=\{0,\ldots,N\}$. An edge is an unordered pair $ij=ji=\{i,j\}$ of distinct vertices. We use $i<j$ when listing unordered edges. In a coordinate difference the order of the subscripts determines the sign, so $z_{ji}=-z_{ij}$ and $w_{ji}=-w_{ij}$. Edges between bodies are \emph{ordinary}, and edges $0j$ are \emph{auxiliary}. Give them the symmetric weights $U_{ji}=U_{ij}$ defined by
\begin{equation}\label{eq:weights}
 U_{ij}=\frac{m_im_j}{r_{ij}}\quad(1\le i<j\le N),\qquad
 U_{0j}=-m_jz_jw_j\quad(1\le j\le N).
\end{equation}
The purpose of the auxiliary edges is to absorb the position terms on the left of the force equations.

Let $S(z)$ be the partition of $I$ by equality of the $z$-coordinates. For each block $S_i\in S(z)$, write $\zeta_i$ for the common value of $z_j$ for $j\in S_i$ and call it the \emph{site} of $S_i$. Define $S(w)$ in the same way. Two bodies cannot occupy the same $z$-site by \eqref{eq:metric}, but one body may share the site of vertex $0$. For example, if the $z$-coordinates are $0,-1,0,1$ in vertex order, the blocks are $\{0,2\},\{1\},\{3\}$. Grouping coincident coordinates avoids division by zero in the balance at each site.

For each block $S_i\in S(z)$ we claim that
\begin{equation}\label{eq:site}
 \sum_{\substack{j\in S_i\\ k\in I\setminus S_i}}
       \frac{U_{jk}}{\zeta_i-z_k}=0 .
\end{equation}
Indeed, for each body $j$ the $w$-equation in \eqref{eq:force} and $z_{jk}w_{jk}=r_{jk}^2$ give
\[
 \sum_{\substack{1\le k\le N\\k\ne j}}\frac{U_{jk}}{z_{jk}}
 =m_j\sum_{\substack{1\le k\le N\\k\ne j}}
        m_k\frac{w_{jk}}{r_{jk}^3}=m_jw_j.
\]
At a nonzero site the block is $\{j\}$ and $U_{j0}/z_j=-m_jw_j$, giving \eqref{eq:site}. At the zero site the ordinary terms contribute $\sum_{j:\,z_j=0}m_jw_j$ over bodies at that site. Each body $k$ outside the site contributes $U_{0k}/(-z_k)=m_kw_k$ through vertex $0$. The total is $\sum_{j=1}^N m_jw_j=0$. Interchanging $z$ and $w$ now proves the same identity for every block of $S(w)$, with precisely the weights in \eqref{eq:weights}.

\subsubsection*{Selecting the edges}
Take any additive valuation $v$ on $\mathscr F$ with value group $\Gamma$. Every ordinary edge has nonzero weight. We may therefore define
\[
 \begin{aligned}
 \gamma&=\max_{\substack{0\le i<j\le N\\ U_{ij}\ne0}}\{-v(U_{ij})\},\\
 E&=\{ij\mid 0\le i<j\le N,\ U_{ij}\ne0,\ -v(U_{ij})=\gamma\}.
 \end{aligned}
\]
The set $E$ is nonempty. When $v$ is the composite valuation from Section~\ref{subsec:valuations}, its definition uses all coordinates in lexicographic order. In this case the first coordinate of the maximum is
\[
 \gamma_0=\max_{\substack{0\le i<j\le N\\ U_{ij}\ne0}}\{-v_0(U_{ij})\}.
\]
The remaining coordinates refine the comparison among weights with $-v_0(U_{ij})=\gamma_0$. More than one edge may still attain the maximum.

Choose a reference edge $i_0j_0\in E$ and put $\rho=1/U_{i_0j_0}$. Then $v(\rho)=\gamma$. All $\rho U_{ij}$ belong to $\mathcal O_v$, and their residues are nonzero exactly on $E$. Write
\[
 u_{ij}=\res_v(\rho U_{ij})
       =\res_v\!\left(\frac{U_{ij}}{U_{i_0j_0}}\right)\in\kappa_v^\ast
       \qquad(ij\in E).
\]
Thus $u_{ij}=u_{ji}$ and $u_{i_0j_0}=1$. We use the same $\rho$ in both coordinate columns. If $U_{ij}\ne0$, then both coordinate differences are nonzero, by \eqref{eq:metric} for an ordinary edge and by \eqref{eq:weights} for an auxiliary one. Their values
\[
 a_{ij}=v(z_{ij}),\qquad b_{ij}=v(w_{ij})
\]
are the $z$- and $w$-\emph{depths} of the edge. They are unchanged on swapping $i$ and $j$ because $v(-1)=0_\Gamma$. We use these depths also for ordinary edges outside $E$. Write $a,b\in\Gamma$ for full left and right depths.

\section{Proof of the main theorem and its consequences}\label{sec:proof}

\subsection{Depth balances and the depth graph}\label{subsec:balances}

We first derive the balances on the selected edges. Throughout this subsection $v$ is any additive valuation on $\mathscr F$ with value group $\Gamma$.

Fix a $z$-depth $l\in\Gamma$ attained by an edge of nonzero weight. Choose $\eta\in\mathscr F^\ast$ with $v(\eta)=l$, for instance a coordinate difference of depth $l$. The conditions $v(z_{jk})\ge l$ and $v(z_{jk})>l$ define equivalence relations on $I$ by the valuation inequality and $v(0)=+\infty$. Write $C$ for a class under the first relation and $D$ for a subclass under the second. Coincident coordinates lie in the same subclass, so the blocks containing any given vertex satisfy $S_i\subseteq D\subseteq C$.

\begin{lemma}[Subclass and depth balances]\label{lem:cuts}
With $l,\eta$ and the two partitions as above, for every subclass $D$,
\begin{equation}\label{eq:cut}
 \sum_{\substack{jk\in E\\ j\in D,\ a_{jk}=l}}
 u_{jk}\res_v\!\left(\frac{\eta}{z_{jk}}\right)=0 .
\end{equation}
Here $k\in C\setminus D$, so the endpoint in $D$ uniquely determines the order of the difference $z_{jk}$. Summing with suitable weights over the classes gives
\begin{equation}\label{eq:sums}
 \sum_{\substack{jk\in E\\a_{jk}=l}}u_{jk}=0 ,
\end{equation}
where each unordered edge occurs once. Both assertions hold in the $w$ column with $w_{jk}$ and $b_{jk}$, using the same $E$ and the same $u_{jk}$.
\end{lemma}

\begin{proof}
First sum \eqref{eq:site} over all blocks $S_i\subseteq D$. For distinct such blocks $S_i,S_{i'}$ and vertices $j\in S_i$, $k\in S_{i'}$, the edge $jk$ contributes $U_{jk}/z_{jk}$ and $U_{kj}/z_{kj}$. These terms cancel by symmetry of the weight and antisymmetry of the difference. Edges within one site never occur. Thus only edges with $j\in D$ and $k\notin D$ remain. For these edges $v(z_{jk})\le l$. Multiply the sum by $\rho\eta$. Every term of nonzero weight satisfies
\[
 v\!\left(\rho\eta\,\frac{U_{jk}}{z_{jk}}\right)
     =\bigl(\gamma+v(U_{jk})\bigr)+\bigl(l-a_{jk}\bigr)\ge0_\Gamma.
\]
Each summand on the right is nonnegative. The residue vanishes unless both are zero, which means $jk\in E$ and $a_{jk}=l$. In that case the residue is $u_{jk}\res_v(\eta/z_{jk})$. Taking residues gives \eqref{eq:cut}.

Next fix $C$ and a reference vertex $j_\ast\in C$. For each $D\subseteq C$ put
\[
 \xi_D=\res_v(z_{j j_\ast}/\eta)\qquad(j\in D).
\]
The quotient belongs to $\mathcal O_v$ since $j,j_\ast\in C$. Changing $j$ within $D$ changes the quotient by an element of positive value, so $\xi_D$ is well defined. Multiply \eqref{eq:cut} by $\xi_D$ and sum over the subclasses of $C$. An edge of depth $l$ joins two different subclasses. Its two endpoint contributions combine to
\[
 u_{jk}\res_v\!\left(
 \frac{z_{j j_\ast}}{z_{jk}}+\frac{z_{k j_\ast}}{z_{kj}}
 \right)
 =u_{jk}\res_v\!\left(\frac{z_{j j_\ast}-z_{k j_\ast}}{z_{jk}}\right)
 =u_{jk}.
\]
Every edge of depth $l$ lies in exactly one $C$. Summing over $C$ proves \eqref{eq:sums}. The $w$-site equations have the same weights, so repeating these two sums in the $w$ column proves both remaining assertions.
\end{proof}

Equation~\eqref{eq:sums} keeps only the depth of an edge. In \eqref{eq:cut} we still know which subclass contains its endpoint. We first use \eqref{eq:sums} to construct a graph and return to \eqref{eq:cut} in the last step of Proposition~\ref{prop:units}.

\subsubsection*{The depth graph}\label{subsec:depth-graph}
Construct a bipartite multigraph with the distinct $z$-depths of edges in $E$ on the left and the distinct $w$-depths on the right. Each edge $ij\in E$ joins $a_{ij}$ to $b_{ij}$ and carries the coefficient $u_{ij}$. Each unordered label occurs only once. Distinct labels with the same depth pair give parallel edges. Equal values on opposite sides still represent distinct vertices.

For the circulation orient the edges from left to right. Equation~\eqref{eq:sums} and its $w$ counterpart give, respectively,
\[
 \sum_{\substack{ij\in E\\a_{ij}=a}}u_{ij}=0,\qquad
 \sum_{\substack{ij\in E\\b_{ij}=b}}u_{ij}=0
 \qquad(a,b\in\Gamma).
\]
The first sum runs over the edges leaving the left vertex $a$. The second runs over the edges entering the right vertex $b$. With a plus sign at the tail and a minus sign at the head, the net coefficient at every vertex vanishes. This is the circulation we will use.

\subsubsection*{Why every edge lies on a cycle}
An edge is a bridge if deleting it disconnects its endpoints in the underlying undirected graph. Suppose $ij$ is a bridge. After deleting it, take the component containing its left endpoint. In the original graph, add the balances at the left vertices of this component and subtract the balances at its right vertices. Every internal edge contributes twice with opposite signs. The only crossing edge is $ij$, so the result is $u_{ij}=0$, contrary to $ij\in E$. Consequently, after deleting any edge, its endpoints are still joined by a path. A shortest such path visits each vertex at most once. Adding the edge back gives a simple undirected cycle through that edge. Two parallel edges give a cycle of length two.

\subsubsection*{What a cycle implies about the masses}

For the current valuation write $d_i=v(m_i)$ for $1\le i\le N$. For each $ij\in E$ we have $v(U_{ij})=-\gamma$, so \eqref{eq:weights} and \eqref{eq:metric} give
\begin{equation}\label{eq:depth}
 a_{ij}+b_{ij}=
 \begin{cases}
  2\gamma+2d_i+2d_j,&1\le i<j\le N,\\
  -\gamma-d_j,&i=0.
 \end{cases}
\end{equation}
Indeed, for an ordinary edge $v(r_{ij})=\gamma+d_i+d_j$ and $a_{ij}+b_{ij}=2v(r_{ij})$. For an auxiliary edge, $U_{0j}=-m_jz_jw_j$ gives $a_{0j}+b_{0j}=-\gamma-d_j$.

Along a simple undirected cycle each step switches columns, so a return to the starting vertex takes an even number of steps. As we traverse the cycle, give each step from left to right a plus sign and each step from right to left a minus sign. These signs alternate. In the alternating sum of the left sides of \eqref{eq:depth}, each vertex contributes its depth once with each sign, so the sum is zero. The same alternating sum on the right gives a relation among $\gamma$ and the $d_i$.

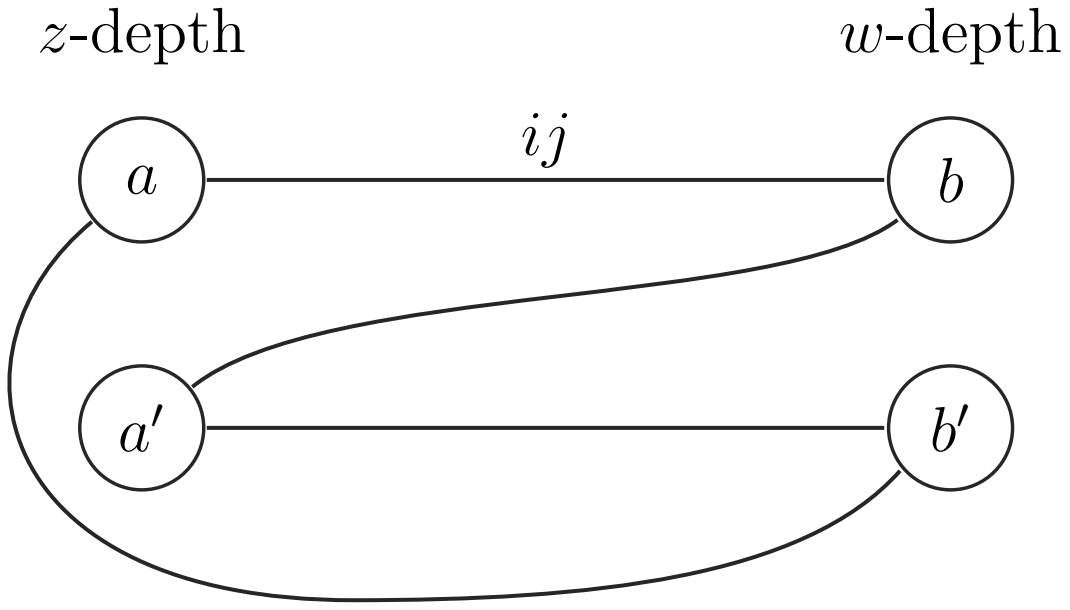
\begin{figure}[!htbp]
 \centering
 \begin{tikzpicture}[
   vertex/.style={circle,draw=black!85,fill=white,line width=.65pt,
     minimum size=8.2mm,inner sep=0pt,font=\normalsize},
   edge/.style={draw=black!85,line width=.75pt,shorten <=.25pt,
     shorten >=.5pt},
   heading/.style={inner sep=0pt,font=\normalsize}]
  \node[heading] at (0,.95) {$z$-depth};
  \node[heading] at (5.35,.95) {$w$-depth};
  \node[vertex] (P) at (0,0) {$a$};
  \node[vertex] (R) at (5.35,0) {$b$};
  \node[vertex] (PP) at (0,-1.64) {$a'$};
  \node[vertex] (RR) at (5.35,-1.64) {$b'$};
  \draw[edge] (P) -- node[above=2pt,inner sep=0pt] {$ij$} (R);
  \draw[edge] (PP.39) .. controls +(39:1.12) and +(217:1.00) ..
       (R.217);
  \draw[edge] (PP) -- (RR);
  \draw[edge] (P.220) .. controls (-1.35,-1.12) and (-1.03,-2.78) ..
       (1.40,-2.78) .. controls (2.96,-2.78) and (4.38,-2.64) ..
       (RR.220);
  \node[inner sep=0pt] at (2.33,-3.46)
       {$(a+b)-(a'+b)+(a'+b')-(a+b')=0$};
 \end{tikzpicture}
 \caption{A four-cycle in the underlying undirected depth graph. The edge $ij$ has depths $(a_{ij},b_{ij})=(a,b)$. Along the cycle $a,b,a',b',a$, each vertex contributes its depth once with each sign.}
 \label{fig:depth-cycle}
\end{figure}

In the four-cycle of Figure~\ref{fig:depth-cycle} the two edges at $b$ give $(a+b)-(a'+b)=a-a'$. The edges at $b'$ give $(a+b')-(a'+b')=a-a'$ as well. Equating these differences gives the alternating sum shown in the figure. Only the underlying undirected graph enters this calculation.

\FloatBarrier

\subsection{A valuation criterion for finite fibres}
\label{subsec:choice}\label{sec:criterion}
We use the ordering of $\Z^{N-2}$ and its basis vectors $e_j$ from Section~\ref{subsec:valuations}. For $N=2$ this group is trivial and the list of basis vectors is empty.

\begin{proposition}\label{prop:units}
Let $K$ be a field of characteristic zero, let $N\ge2$ and fix $m\in\mathcal D(\mathfrak m)(K)$. Suppose that after relabelling there is an additive valuation $\nu\colon K^\ast\to\Z^{N-2}$ with
\begin{equation}\label{eq:mass-valuation}
 \nu(m_1)=\nu(m_2)=\nu(m_1+m_2)=0,\qquad
 \nu(m_j)=e_j\quad(3\le j\le N).
\end{equation}
Let $\widetilde m\colon\Spec(\overline K)\to\mathcal D(\mathfrak m)$ be the geometric point induced by $m$ via $K\hookrightarrow\overline K$. Then the geometric fibre
\[
 \mathcal C_m=\mathcal C_N\times_{\mathcal D(\mathfrak m),\,\widetilde m}
              \Spec(\overline K)
\]
is finite over $\overline K$. In particular, only finitely many triples $(z,w,r)$ over $\overline K$ satisfy \eqref{eq:metric}--\eqref{eq:force} for these masses.
\end{proposition}

\noindent\textit{Proof of Proposition~\ref{prop:units}. Choice of labels and of a point on the curve.} To justify the relabelling in \eqref{eq:mass-valuation}, permute the masses, positions and signed distances together. In the new labels, the transformation with $t=r_{12}/z_{21}$ restores the rotation normalization in \eqref{eq:force}. Reversing the permutation and restoring the original slice gives the inverse, by uniqueness of the representative. Both maps are regular since every $r_{ij},z_{ij},w_{ij}$ for distinct bodies is invertible by \eqref{eq:metric}. We may therefore fix the labels in \eqref{eq:mass-valuation} once and for all. We call the body labels $3,\ldots,N$ the \emph{free labels}. An edge bears a free label if either endpoint belongs to this list.

Suppose for contradiction that the geometric fibre has positive dimension. Section~\ref{subsec:curve-valuation} gives an integral curve $Y$, its smooth projective model $X$ over $\overline K$ and at least one nonconstant distance. We need a pole of an ordinary weight at a point where the distinguished distance $r_{12}$ has no pole.

If $r_{12}$ is nonconstant, choose $P\in X(\overline K)$ at one of its zeros. Otherwise $r_{12}\in\overline K^\ast$ and we choose $P$ at a zero of another nonconstant distance. Both choices are possible by the surjectivity proved in Section~\ref{subsec:curve-valuation}. From this point on, $v$ denotes the composite valuation at $P$ from Section~\ref{subsec:valuations}, formed using the mass valuation $\nu$. For the vanishing distance $r_{ij}$, the masses are nonzero constants, so $-v_0(U_{ij})=v_0(r_{ij})>0$. The maximum defining $\gamma_0$ is at least this large. Our choice of $P$ therefore gives
\begin{equation}\label{eq:base}
 \gamma_0>0,\qquad v_0(r_{12})\ge0 .
\end{equation}
The first inequality will restrict cycles. The second will allow us to compare the full depths of the auxiliary edges in Section~\ref{proof:units}.

For this composite valuation, $d_i=v(m_i)=(0,\nu(m_i))$. The cycle argument uses individual mass coordinates even for values of functions in $\mathscr F^\ast$. We identify the extended value group $\Gamma_m=\widetilde\nu(\overline K^\ast)$ in those coordinates. Every $f_0\in\overline K^\ast$ occurs as the leading coefficient $u(P)$ of $f=s^nu$, by taking $f=f_0$. Write the minimal polynomial of $f_0$ over $K$ as $\sum_h c_hT^h$. Among the nonzero terms $c_h f_0^h$ at least two have least value, since a unique term of least value would give their sum a finite value. For two such exponents $h<h^\prime$,
\[
 (h^\prime-h)\widetilde\nu(f_0)=\nu(c_h)-\nu(c_{h^\prime})\in\Z^{N-2}.
\]
Thus every value has a positive integer multiple in $\Z^{N-2}$. Dividing that multiple by the integer identifies the value with a vector in $\Q^{N-2}$. This is well defined and order preserving, since multiplication by a positive integer preserves and reflects order in a totally ordered abelian group. Conversely, taking roots of $m_j$ of arbitrary positive integer order shows that the value group contains all rational multiples of $e_j$ for every free $j$. These vectors generate $\Q^{N-2}$. Hence
\[
 \Gamma=\Z\times\Q^{N-2},\qquad
 d_1=d_2=0_\Gamma,\qquad d_j=(0,e_j)\quad(j\ge3).
\]
The next lemma restricts the edges and cycles that can occur in the depth graph. We resume the proof of Proposition~\ref{prop:units} in Section~\ref{proof:units}.

\subsection{Cycles in the depth graph}\label{subsec:restrictions}
We now use \eqref{eq:mass-valuation} and the first inequality in \eqref{eq:base}. We will need the second inequality only in Section~\ref{proof:units}.

\begin{lemma}\label{lem:prune}
Let $v$ be the composite valuation at $P$ associated with a mass valuation satisfying \eqref{eq:mass-valuation}. If $\gamma_0>0$, every simple undirected cycle in the depth graph of $E$ contains both auxiliary edges $01$ and $02$.
\end{lemma}

\begin{proof}
Traverse a simple cycle as in Section~\ref{subsec:balances}, with a plus sign from left to right and a minus sign from right to left. The alternating sum of \eqref{eq:depth} is zero. Since the masses have order zero at $P$, the first coordinate of the depth sum is $2\gamma_0$ on ordinary edges and $-\gamma_0$ on auxiliary edges.

There are equally many steps of each sign. Adding $\gamma_0$ to the first coordinate of each depth sum therefore leaves the alternating sum unchanged. Each ordinary edge now contributes $\pm3\gamma_0$ and each auxiliary edge contributes zero. Since $\gamma_0>0$, equally many ordinary edges have each sign. Since the total counts agree, so do the counts for auxiliary edges. Thus the terms in $\gamma$ in \eqref{eq:depth} cancel in every coordinate.

\medskip
\noindent\textit{Cycles containing an auxiliary edge.} Fix a free label $j$. In the mass coordinate indexed by $j$, each ordinary edge bearing $j$ contributes $2$ or $-2$ to the remaining sum by \eqref{eq:mass-valuation}. The only other possible contribution is $1$ or $-1$ from $0j$. A simple cycle uses that edge at most once, so its presence would make the sum an odd integer. This is impossible since the alternating sum is zero. Hence no such $0j$ occurs. The only possible auxiliary edges are $01$ and $02$. Since the two signs occur equally often among auxiliary edges, a cycle containing either must contain both.

\medskip
\noindent\textit{Excluding a cycle of ordinary edges.} Suppose the cycle has only ordinary edges. The single edge $12$ cannot form a cycle, so some free label occurs. Let $j$ be the least such label. The same mass-coordinate calculation shows that the edges bearing $j$ occur equally often with each sign. Read just the edges bearing $j$ in cyclic order. Since both signs occur, some positive edge $jh$ is followed in this list by a negative edge $jk$. The intervening path along the cycle contains no edge bearing $j$. The two edges are distinct, so $h\ne k$.

To compare their depths, keep the primary coordinate and the mass coordinates through $j$. The projection
\[
 \begin{aligned}
 \pi\colon\Z\times\Q^{N-2}&\longrightarrow\Z\times\Q^{j-2},\\
 (n,\beta_3,\ldots,\beta_N)&\longmapsto(n,\beta_3,\ldots,\beta_j)
 \end{aligned}
\]
is additive and preserves weak inequalities because it keeps an initial segment in lexicographic order. We have $\pi(d_j)>0$. Every other label $i$ on the cycle is $1$, $2$ or greater than $j$, so $\pi(d_i)=0$.

The intervening path runs from the right endpoint of $jh$ to the right endpoint of $jk$. It has even length, possibly zero. By \eqref{eq:depth}, the projected depths at the ends of each edge of this path sum to $2\pi(\gamma)$, since none of these edges bears $j$. Group the steps in pairs starting at the right endpoint of $jh$. The two edges in each pair share a left endpoint, so their projected right depths agree. This gives $\pi(b_{jh})=\pi(b_{jk})$. Both $jh$ and $jk$ have projected depth sum $2\pi(\gamma)+2\pi(d_j)$, so $\pi(a_{jh})=\pi(a_{jk})$ as well.

Now consider the third side $hk$ of the triangle of bodies $j,h,k$. The valuation inequality applied to $z_{hk}=z_{jk}-z_{jh}$ and $w_{hk}=w_{jk}-w_{jh}$ gives
\[
 \pi(a_{hk})\ge\pi(a_{jh}),\qquad \pi(b_{hk})\ge\pi(b_{jh}).
\]
Whether or not $hk$ is selected, \eqref{eq:metric} and \eqref{eq:weights} give $-v(U_{hk})=v(r_{hk})-d_h-d_k$. Since $\pi(d_h)=\pi(d_k)=0$, we obtain
\[
 \begin{aligned}
 2\pi(-v(U_{hk}))&=\pi(a_{hk})+\pi(b_{hk})\\
 &\ge\pi(a_{jh})+\pi(b_{jh})
   =2\pi(\gamma)+2\pi(d_j)>2\pi(\gamma).
 \end{aligned}
\]
But $U_{hk}\ne0$, so the definition of $\gamma$ gives $-v(U_{hk})\le\gamma$. Its projection contradicts the strict inequality above. This rules out a cycle of ordinary edges and proves the lemma.
\end{proof}

\Needspace{10\baselineskip}
\subsection{Completion of the valuation criterion}\label{proof:units}
\begin{proof}[Completion of the proof of Proposition~\ref{prop:units}]
Keep the curve, point and valuation from Section~\ref{subsec:choice}. The set $E$ is nonempty, and every selected edge lies on a simple cycle by Section~\ref{subsec:balances}. Lemma~\ref{lem:prune} therefore gives $01,02\in E$.

\medskip
\noindent\textit{The two auxiliary edges are parallel.} For $i=1,2$ we have $d_i=0_\Gamma$ and hence $b_{0i}=-\gamma-a_{0i}$ by \eqref{eq:depth}. Suppose $a_{01}\ne a_{02}$. Then $b_{01}$ and $b_{02}$ are unequal in the reverse order. Since $z_0=w_0=0$, the values of $z_i,w_i$ are $a_{0i},b_{0i}$. In each of the differences $z_{12},w_{12}$ the smaller value occurs just once and is therefore the value of the difference. By \eqref{eq:metric},
\[
 \begin{aligned}
 2v(r_{12})&=\min\{a_{01},a_{02}\}+\min\{b_{01},b_{02}\}\\
           &=-\gamma-\lvert a_{01}-a_{02}\rvert ,
 \end{aligned}
\]
where $\lvert x\rvert=\max\{x,-x\}$ in the ordered group. Taking first coordinates gives $2v_0(r_{12})\le-\gamma_0<0$, contrary to \eqref{eq:base}. Thus $a_{01}=a_{02}$ and consequently $b_{01}=b_{02}$.

By Lemma~\ref{lem:prune}, every simple cycle contains both parallel edges. At each common endpoint they account for both edges of the cycle incident there. Thus the only possible simple cycle is the two-edge cycle formed by $01$ and $02$. Since every selected edge lies on a simple cycle, $E=\{01,02\}$. The balance \eqref{eq:sums} at their common left endpoint gives $u_{01}+u_{02}=0$.

\medskip
\noindent\textit{The subclass balances determine the coordinate ratios.} The two depth balances give the same relation between $u_{01}$ and $u_{02}$. We now use \eqref{eq:cut} to determine whether bodies $1$ and $2$ lie in the same subclass in each column.

In the $z$ column we have $v(z_1)=v(z_2)=a_{01}=a_{02}$. Apply \eqref{eq:cut} at depth $a_{01}$ to the subclass containing body~$1$, with numerator $z_1$. Since $v(z_{10})=a_{01}$, vertex~$0$ lies outside this subclass. As $z_{10}=z_1$, edge $01$ contributes $u_{01}\res_v(z_1/z_{10})=u_{01}\ne0$. The only other edge in $E$ is $02$, so it too must contribute. Since vertex~$0$ lies outside, body~$2$ must belong to the same subclass as body~$1$. By definition, $v(z_{12})>a_{01}$. Hence
\[
 v\!\left(\frac{z_1}{z_2}-1\right)
 =v(z_{12})-a_{01}>0_\Gamma,\qquad \res_v(z_1/z_2)=1 .
\]

In the $w$ column we have $v(w_1)=v(w_2)=b_{01}=b_{02}$. Apply the $w$ version of \eqref{eq:cut} at depth $b_{01}$ to the subclass containing body~$1$, with numerator $w_1$. Again $0$ lies outside this subclass and edge $01$ contributes $u_{01}\res_v(w_1/w_{10})=u_{01}\ne0$. Thus $02$ must contribute, so body~$2$ lies in the same subclass as body~$1$. Hence $v(w_{12})>b_{01}=v(w_2)$ and $\res_v(w_1/w_2)=1$.

\medskip
\noindent\textit{The mass sum gives the contradiction.} The relation $u_{01}+u_{02}=0$ gives $u_{01}/u_{02}=-1$ since $u_{02}\ne0$. Both normalized weights $\rho U_{01}$ and $\rho U_{02}$ are units. Taking their ratio cancels $\rho$, and the two coordinate ratios just computed have residue one. Using \eqref{eq:weights}, we obtain
\[
 -1=\frac{u_{01}}{u_{02}}
 =\res_v\!\left(\frac{\rho U_{01}}{\rho U_{02}}\right)
 =\res_v\!\left(\frac{m_1}{m_2}\frac{z_1}{z_2}\frac{w_1}{w_2}\right)
  =\res_v(m_1/m_2).
\]
Adding $1$ gives $\res_v((m_1+m_2)/m_2)=0$. On the other hand, \eqref{eq:mass-valuation} gives
\[
 v\!\left(\frac{m_1+m_2}{m_2}\right)
   =\bigl(0,\nu(m_1+m_2)-\nu(m_2)\bigr)=0_\Gamma .
\]
An element of value zero has nonzero residue. This contradiction excludes positive dimension. By Section~\ref{subsec:family}, the geometric fibre is finite over $\overline K$.
\end{proof}

\Needspace{9\baselineskip}
\phantomsection\label{ex:roberts}
\begin{remark}[A signed five-body family]
The modified Roberts family \cite[p.~543]{AK} illustrates the role of the mass condition in Lemma~\ref{lem:prune}. Relabel the bodies, double the masses and scale all lengths by $2^{1/3}$. For $m=(1,1,1/4,1,1)$ take
\[
 q_1=(-h,0),\quad q_2=(h,0),\quad q_3=(0,0),\quad
 q_4=(0,-H),\quad q_5=(0,H),
\]
where $h,H>0$ and $h^2+H^2=2^{2/3}$. Give each side of the rhombus distance $2^{1/3}$ and take
\[
 r_{12}=2h,\qquad r_{45}=2H,\qquad r_{13}=r_{23}=-h,\qquad r_{34}=r_{35}=-H.
\]
The metric and rotation conditions hold, and symmetry gives the centre conditions and the force equation at body $3$. At an outer body $i$, the contributions of the opposite body and the centre cancel since $2/(2|q_i|)^3+(1/4)/(-|q_i|)^3=0$. The other two bodies contribute $2q_i/(2^{1/3})^3=q_i$. Varying $h$ therefore gives a curve of signed solutions. The identity $2r_{13}+r_{12}=0$ rules out an all-positive distance vector.

On the branch with $H(0)=2^{1/3}$, the derivative of $h^2+H^2$ with respect to $H$ is nonzero at $h=0$. We may therefore use $h$ as a local parameter and take orders there. Only $r_{12},r_{13},r_{23}$ vanish, each to order one, and all auxiliary weights are regular. The three selected edges have depth pair $(1,1)$ and
\[
 U_{12}+U_{13}+U_{23}=\frac1{2h}-\frac1{4h}-\frac1{4h}=0.
\]
Thus $12$ and $13$ form a two-edge cycle of ordinary edges. Its only free label is $3$. Here $m_3=(m_1+m_2)^{-2}$, so $\nu(m_1+m_2)=0$ forces $\nu(m_3)=0$. This contradicts the requirement $\nu(m_3)=e_3$ in \eqref{eq:mass-valuation}. Without a positive contribution from $m_3$, the third-side argument in Lemma~\ref{lem:prune} gives no strict inequality.
\end{remark}

\Needspace{11\baselineskip}
\subsection{Proof of the main theorem}
\label{proof:main}\label{sec:spec}
\begin{proof}[Proof of Theorem~\ref{thm:main}]
\textit{Part~(1) for two bodies.} Subtract the $z$-equation for body~$1$ from that for body~$2$ in \eqref{eq:force}. Since $z_{21}=r_{12}\ne0$, we obtain
\[
 z_{21}=\frac{(m_1+m_2)z_{21}}{r_{12}^3},
 \qquad r_{12}^3=m_0.
\]
The three roots are distinct because $m_0\ne0$ and the field has characteristic zero. For each root, the rotation and centre conditions give
\[
 z_1=w_1=-\frac{m_2}{m_0}r_{12},\qquad
 z_2=w_2=\frac{m_1}{m_0}r_{12}.
\]
Substitution verifies both force equations. Thus the fibre has exactly three geometric points and is finite by Section~\ref{subsec:family}. We may take $P_2=1$. For positive masses exactly one root gives a positive distance.

\medskip
\noindent\textit{The two bases for $N\ge3$.} Use $\mathcal D(\mathfrak m)$ for part~(1) and $\mathcal H\cap\mathcal D(\mathfrak m)_{\Q(\ell_1,\ldots,\ell_N)}$ for part~(2). The first is a nonempty affine open of the full mass space. The second is a nonempty affine open of the hyperplane, since every positive point of $\mathcal H$ has $\mathfrak m\ne0$. Each is integral. In its own function field the generic mass vector has all masses and their sum nonzero.

For both bases we choose $m_3,\ldots,m_N$ as independent variables over a suitable coefficient field. On the hyperplane we can do this by solving the linear relation for $m_2$ after relabelling. In each case the monomial valuation of Section~\ref{subsec:valuations} is trivial on the coefficient field and satisfies $\nu(m_j)=e_j$ for $j\ge3$. To apply Proposition~\ref{prop:units}, we need only check that $m_1,m_2,m_1+m_2$ all have value zero.

\medskip
\noindent\textit{Full mass space.} The coefficient field is the rational function field $\Q(m_1,m_2)$ in the first two mass coordinates. Its elements $m_1,m_2,m_1+m_2$ are nonzero, so all three have value zero.

\medskip
\noindent\textit{Mass hyperplane.} Relabel so that $\ell_1>0>\ell_2$. Solving for $m_2$ gives
\[
 m_2=-\frac{\ell_1}{\ell_2}m_1
       -\sum_{j=3}^N\frac{\ell_j}{\ell_2}m_j.
\]
The independent coordinates $m_1,m_3,\ldots,m_N$ give the coefficient field $\Q(\ell_1,\ldots,\ell_N)(m_1)$, so $\nu(m_1)=0$. As polynomials in $m_3,\ldots,m_N$, the expressions $m_2$ and $m_1+m_2$ have constant terms $-(\ell_1/\ell_2)m_1$ and $(1-\ell_1/\ell_2)m_1$, respectively. Both are nonzero because $\ell_1/\ell_2<0$. Thus $m_2$ and $m_1+m_2$ also have value zero.

\medskip
\noindent\textit{The open sets.} Proposition~\ref{prop:units} now gives a finite geometric generic fibre on each base. Applying the localization of Section~\ref{subsec:localization} in their respective coordinate rings gives a nonempty principal open in each base on which every geometric fibre is finite.

For the full mass space, $R=\Q[m_1,\ldots,m_N][1/\mathfrak m]$, and the open is $\Spec R_g$ for some $0\ne g\in R$. Multiply $g$ by a sufficiently high power of $\mathfrak m$ to obtain a nonzero $P_N\in\Q[m_1,\ldots,m_N]$. Since $\mathfrak m$ is a unit in $R$, this leaves the open set unchanged and gives $\Spec R_g=\mathcal D(\mathfrak m P_N)$. On the hyperplane write $V_{\mathcal H}$ for the relative open produced by localization over $\Q(\ell_1,\ldots,\ell_N)$.

\Needspace{9\baselineskip}
\medskip
\noindent\textit{Physical configurations.} On each base under consideration, the positive real points form a nonempty Euclidean open set in the independent real coordinates. A polynomial vanishing there must vanish identically. Thus the positive points are Zariski dense and meet the respective opens.

For any positive real mass vector in either open, take $\Omega=\C$. Among the finitely many signed solutions retain those with $w_i=\overline{z_i}$ and all $r_{ij}>0$. The normalization proved in Section~\ref{sec:mass} gives exactly one such solution in each labelled physical similarity class. There are therefore only finitely many such classes.
\end{proof}

\begin{remark}
Over any field of characteristic zero, consider a hyperplane through the origin defined by a linear form with two distinct nonzero coefficients. The argument for part~(2) still applies. After relabelling them as $\ell_1,\ell_2$, the constant terms of $m_2$ and $m_1+m_2$ above are still nonzero. The total mass has the same nonzero constant term as $m_1+m_2$, so the generic mass vector lies in $\mathcal D(\mathfrak m)$. The same calculation and localization give a nonempty relative open set of finite fibres on each such hyperplane. The open set here may depend on the hyperplane.
\end{remark}

\subsection{A common polynomial and two fixed masses}
\label{subsec:common}\label{sec:common}
Theorem~\ref{thm:main} gives separate open sets for the full mass space and each allowed hyperplane. We now construct one polynomial that works on all these spaces and also after any two masses are fixed at positive values. Write $M=(M_1,\ldots,M_N)$ for the mass coordinates, reserving $m_i,m_j$ for the two fixed values. At a mass vector $M$ we denote the value of the mass polynomial by $\mathfrak m(M)$ and the geometric fibre by $\mathcal C_M$.

For distinct labels $i,j$ and fixed masses $m_i,m_j>0$, possibly equal, define the slice
\[
 \mathcal S=\mathcal D(\mathfrak m)_{\Q(m_i,m_j)}
       \cap\{M_i=m_i,\ M_j=m_j\}.
\]
Projection onto the remaining coordinates identifies $\mathcal S$ with the open subset of $\A^{N-2}_{\Q(m_i,m_j)}$ given by
\[
 \Bigl(m_i+m_j+\sum_{k\notin\{i,j\}}M_k\Bigr)
 \prod_{k\notin\{i,j\}}M_k\ne0 ,
\]
where $k$ runs over the remaining body labels. For $N=2$ the empty sum is zero and the empty product is one, so $\mathcal S=\A^0_{\Q(m_i,m_j)}$.

\subsubsection*{Mass scaling}\label{subsec:scaling}
Let $\Omega$ be an algebraically closed extension of $\Q$. For $M\in\mathcal D(\mathfrak m)(\Omega)$ and $\alpha\in\Omega^\ast$, we have $\mathfrak m(\alpha^3M)=\alpha^{3(N+1)}\mathfrak m(M)\ne0$. The map
\[
 \mathcal C_M\longrightarrow\mathcal C_{\alpha^3 M},\qquad
 (z,w,r)\longmapsto(\alpha z,\alpha w,\alpha r)
\]
is an isomorphism. Indeed the metric equation scales by $\alpha^2$, the centre equations by $\alpha^4$ and the rotation normalization by $\alpha$. Each term of the $z$ force scales as
\[
 (\alpha^3 M_j)\frac{\alpha z_{ij}}{(\alpha r_{ij})^3}
    =\alpha M_j\frac{z_{ij}}{r_{ij}^3},
\]
as required, and the $w$ equation behaves identically. Scaling by $\alpha^{-1}$ gives the inverse. Since every $u\in\Omega^\ast$ has a cube root in $\Omega$, this gives an isomorphism between $\mathcal C_M$ and $\mathcal C_{uM}$ for any such $u$.

In particular, the \hyperref[ex:roberts]{five-body family} gives an infinite signed fibre at every positive multiple of $(1,1,1/4,1,1)$. Any polynomial satisfying Theorem~\ref{thm:main}(1) must vanish on this ray. This observation concerns signed solutions only.

\begin{corollary}[A common mass polynomial]\label{cor:common}
For every $N\ge2$, there is a homogeneous polynomial $P_N\in\Q[M_1,\ldots,M_N]$ satisfying Theorem~\ref{thm:main}(1) whose restriction to every slice $\mathcal S$ with two fixed positive masses is nonzero and, for $N\ge3$, whose restriction to every allowed mass hyperplane is nonzero. Thus $\mathcal D(\mathfrak m P_N)$ meets each of these spaces in a nonempty relative open on which every geometric fibre is finite.
\end{corollary}

\begin{proof}
For $N=2$ take $P_2=1$ by the two-body calculation in Section~\ref{proof:main}. Each fixed pair of positive masses then gives a point of $\mathcal D(\mathfrak m)$ with finite geometric fibre.

Assume $N\ge3$. Let $\mathcal T\subseteq\mathcal D(\mathfrak m)$ be the locus of positive-dimensional geometric fibres of $\pi_N$, and let $Z$ be its Zariski closure in $\A^N_\Q$. Since $\pi_N$ is of finite presentation, the locus of fibres of any given dimension is locally constructible, hence constructible on our affine base \cite[\href{https://stacks.math.columbia.edu/tag/05F9}{Tags~05F9} and \href{https://stacks.math.columbia.edu/tag/054C}{054C}]{Stacks}. The number of variables bounds the fibre dimensions, so $\mathcal T$ is a finite union of these constructible sets. Theorem~\ref{thm:main}(1) gives a nonzero polynomial vanishing on $\mathcal T$, so $Z$ is proper. If $Z$ is empty, every geometric fibre over $\mathcal D(\mathfrak m)$ is finite, and $P_N=1$ works since each of the required spaces contains positive points. Assume henceforth that $Z$ is nonempty.

\medskip
\noindent\textit{No allowed hyperplane lies in the closure.} Work over $\C$, using the given real coefficients to base change each allowed $\mathcal H$ to $\mathcal H_{\C}$. The preimage $\mathcal T_{\C}$ is still the positive-dimensional geometric fibre locus, since fibre dimension is invariant under base change \cite[\href{https://stacks.math.columbia.edu/tag/05F8}{Tag~05F8}]{Stacks}. Its closure is $Z_{\C}$. Indeed, write $\mathcal T$ as a finite union of nonempty principal opens in irreducible closed subsets, using constructibility. Each piece is given inside some $\Spec \Lambda$ with $\Lambda$ a domain by a nonzero $f\in \Lambda$. Multiplication by $f$ remains injective on $\Lambda\otimes_\Q\C$ because tensoring over $\Q$ is exact. The localization map at $f$ is therefore injective, so the open where $f\ne0$ is dense in $\Spec(\Lambda\otimes_\Q\C)$. Taking the finite union proves the assertion about closures.

Suppose that $\mathcal H_{\C}\subseteq Z_{\C}$. Since $Z_{\C}$ is a proper closed subset of $\A^N_{\C}$ and $\mathcal H_{\C}$ is irreducible of dimension $N-1$, the hyperplane is an irreducible component of $Z_{\C}$. Removing all other components leaves a nonempty subset open in both $Z_{\C}$ and $\mathcal H_{\C}$. By irreducibility of the hyperplane, this subset meets $(V_{\mathcal H})_{\C}$. The intersection is open in this subset and hence in $Z_{\C}$. It must therefore meet the dense set $\mathcal T_{\C}$, contradicting finiteness on $(V_{\mathcal H})_{\C}$.

\medskip
\noindent\textit{A homogeneous polynomial over $\Q$.} By the \hyperref[subsec:scaling]{mass scaling isomorphism}, $\mathcal T$ and therefore $Z$ are invariant under multiplication by every nonzero rational scalar. Hence the ideal $I(Z)$ is homogeneous. To see this, take $0\ne f\in I(Z)$. For every $u\in\Q^\ast$ the polynomial $f(uM)$ belongs to $I(Z)$. Viewed as a polynomial in $u$, $f(uM)$ has the homogeneous parts of $f$ as its coefficients. Interpolation at $\deg f+1$ distinct nonzero rational values of $u$ expresses each coefficient as a rational linear combination of the corresponding values of $f(uM)$. Thus every homogeneous part of $f$ belongs to $I(Z)$.

Since the polynomial ring is Noetherian, the nonzero homogeneous parts of a finite generating set give homogeneous generators $f_i$ of $I(Z)$ over $\Q$. Their degrees are positive because $Z$ is nonempty. Let $\Delta$ be the largest of these degrees and put
\[
 P_N(M)=\sum_i\left(\sum_{j=1}^N M_j^2\right)^{\Delta-\deg f_i} f_i(M)^2.
\]
Each term has degree $2\Delta$. Over every extension field, $P_N$ vanishes on $Z$, so $P_N(M)\ne0$ excludes $\mathcal T$. At a nonzero real vector the coefficient of every square is positive. Thus $P_N(M)=0$ there precisely when all the $f_i(M)$ vanish. The same equivalence holds at the origin by homogeneity. In particular, $P_N$ is nonzero since $Z$ is proper and $\mathbb R^N$ is Zariski dense in $\A^N_{\C}$.

\medskip
\noindent\textit{Nonvanishing on hyperplanes and slices.} Each allowed $\mathcal H_{\C}$ has a Zariski dense set of positive real points by Section~\ref{proof:main}. Since $\mathcal H_{\C}$ is not contained in $Z_{\C}$, it contains a positive point outside $Z_{\C}$, where $P_N$ is nonzero.

\Needspace{7\baselineskip}
Now fix any two distinct labels $i,j$ and any positive values $m_i,m_j$. The hyperplane $m_jM_i=m_iM_j$ is allowed, so we can choose a positive point $M$ on it with $P_N(M)\ne0$. Set $u=m_i/M_i=m_j/M_j$. Then $uM$ belongs to $\mathcal S$ and
\[
 P_N(uM)=u^{\deg P_N}P_N(M)\ne0.
\]
Thus the same polynomial works for every choice of the two labels and their masses. On each of the required spaces, $\mathcal D(\mathfrak m P_N)$ is a nonempty relative open set disjoint from $\mathcal T$, so every geometric fibre there is finite.

One can also choose $P_N$ symmetric. Relabelling and restoring the rotation normalization as in Section~\ref{subsec:choice} preserve $\mathcal T$ and hence $Z$. The sum of $P_N$ over all permutations of its arguments still vanishes on $Z$ and has the same real zero set and degree, since its summands are nonnegative on real points.
\end{proof}

\Needspace{14\baselineskip}
For the next corollary we take $i=1$ and $j=2$ to simplify the notation.

\begin{corollary}\label{cor:prescribed}
For every $N\ge2$ and every fixed pair of positive masses $m_1,m_2$, there is a nonempty Zariski open subset $V\subseteq\A^{N-2}_{\Q(m_1,m_2)}$ such that for every algebraically closed extension $\Omega/\Q(m_1,m_2)$ and every $(M_3,\ldots,M_N)\in V(\Omega)$, the vector $M=(m_1,m_2,M_3,\ldots,M_N)$ belongs to $\mathcal D(\mathfrak m)(\Omega)$ and $\mathcal C_M$ is finite.
\end{corollary}

\begin{proof}[Proof of Corollary~\ref{cor:prescribed}]\phantomsection\label{proof:pair}
Fix $m_1,m_2>0$ and choose $P_N$ as in Corollary~\ref{cor:common}. In the remaining coordinates of $\mathcal S$, take $V\subseteq\A^{N-2}_{\Q(m_1,m_2)}$ to be the open set defined by
\[
 (\mathfrak m P_N)(m_1,m_2,M_3,\ldots,M_N)\ne0.
\]
The polynomial after substitution has coefficients in $\Q(m_1,m_2)$. By Corollary~\ref{cor:common}, the intersection of $\mathcal D(\mathfrak m P_N)$ with $\mathcal S$ is nonempty and every geometric fibre on it is finite. Projection onto the last $N-2$ coordinates identifies this intersection with $V$. For $N=2$, $P_2=1$ and the condition holds at the unique point of $\A^0_{\Q(m_1,m_2)}$.
\end{proof}

\begin{remark}[Affine constraints]
The same polynomial restricts nontrivially to any real affine subspace of codimension at most two that contains a positive mass vector and does not contain the origin. For $N=2$ this follows from $P_2=1$. For $N\ge3$ write the subspace as $x+W$ with $x\notin W$. Its linear span $\mathbb R x+W$ has dimension $1+\dim W\ge N-1$, so it is either the full space or an allowed hyperplane. The nonzero scalar multiples of $x+W$ fill this span except for $W$. If $P_N$ vanished on $x+W$, homogeneity would force it to vanish on this dense subset and hence on the whole span, contrary to Corollary~\ref{cor:common}. For a codimension-two subspace through the origin the span has the same codimension, so this argument does not apply.
\end{remark}

\begin{remark}[Fixing a third mass]
Fix $N\ge3$ and $m_1,m_2>0$, and choose $P_N$ as in Corollary~\ref{cor:common}. For all but at most $\deg P_N$ positive values of $m_3$, the geometric fibre is finite on a nonempty open set of the remaining mass space. To see this, put $u=m_2/m_1$. By Corollary~\ref{cor:common} applied to the masses $1,u$, the polynomial $P_N(1,u,T,M_4,\ldots,M_N)$ is nonzero. Regard it as a polynomial in $M_4,\ldots,M_N$ with coefficients in $\Q(u)[T]$. Fix one nonzero coefficient. Its degree in $T$ is at most $\deg P_N$. For $N=3$, the only coefficient is $P_3(1,u,T)$ itself. By homogeneity,
\[
 P_N(m_1,m_2,m_3,M_4,\ldots,M_N)
 =m_1^{\deg P_N}P_N\bigl(1,u,m_3/m_1,M_4/m_1,\ldots,M_N/m_1\bigr).
\]
Since $m_1\ne0$, the change of variables $M_j\mapsto M_j/m_1$ for $j\ge4$ is invertible. Thus, if the left-hand side vanishes identically, every coefficient must vanish at $T=m_3/m_1$. In particular, $m_3/m_1$ must be a root of the chosen coefficient. There are at most $\deg P_N$ such ratios, all algebraic over $\Q(u)$. The restriction of $\mathfrak m$ is nonzero since we can take all the remaining masses positive. Thus whenever the restriction of $P_N$ is nonzero, $\mathfrak m P_N\ne0$ defines the desired nonempty open set over $\Q(m_1,m_2,m_3)$, just as in Corollary~\ref{cor:prescribed}. For $N=3$, the remaining mass space is a point.

In particular, if $m_3/m_1$ is transcendental over $\Q(u)$, the conclusion holds for every $N\ge3$, although the open set may depend on $N$. The bound on exceptions is for each fixed pair $m_1,m_2$. It gives no bound on the total number of exceptional triples up to scaling. If the restriction vanishes identically, this criterion gives no conclusion about finiteness.
\end{remark}

\Needspace{17\baselineskip}
\subsection{The distance equations of Jensen and Leykin}\label{subsec:distances}
We now deduce the generic finiteness conjectured by Jensen and Leykin \cite[\S\S2.2--2.3, Conjecture~2.1]{JL} for their distance equations with all distances nonzero. The four-point determinants leave one possible obstruction to planar realization, a Gram matrix of rank four on five labels. The nonsymmetric equations exclude it.

Work over an algebraically closed field $\Omega$ of characteristic zero. For now assume only that the individual masses are nonzero. For $i\ne j$, let $R_{ij}=R_{ji}\ne0$ denote the distance variable in the normalization of \cite{JL}. Set $R_{ii}=0$ for all $i$. For each four-element set $J$ of body labels the Cayley--Menger equation is
\[
 \det C_J=0,\qquad
 C_J=\begin{pmatrix}0&\mathbf 1^{t}\\
                     \mathbf 1&(R_{ij}^2)_{i,j\in J}\end{pmatrix},
\]
where $\mathbf 1$ is the column of four ones. The nonsymmetric Albouy--Chenciner equations are
\[
 \sum_{k\ne i}m_k(R_{ik}^{-3}-1)
        (R_{jk}^2-R_{ik}^2-R_{ij}^2)=0
        \qquad(i\ne j).
\]
We impose these equations for every ordered pair. Adding the equations for $(i,j)$ and $(j,i)$ gives the corresponding symmetric equation.

\medskip
\noindent\textit{Claim.} For every solution of this system there are points $Q_i\in\Omega^2$ such that $(Q_i-Q_j)^2=R_{ij}^2$ for all pairs, where $x^2=x\cdot x$ for the standard bilinear dot product.

\begin{proof}
\textit{Reduction to five points.} For each label $i$ form the matrix
\[
 G^{(i)}_{jk}=\frac{R_{ij}^2+R_{ik}^2-R_{jk}^2}{2}
             \qquad(j,k\ne i).
\]
This is the Gram matrix of the differences from $Q_i$ in any realization. To construct one, let $d=\operatorname{rank}G^{(1)}$. Diagonalizing this symmetric matrix by congruence and taking square roots of the nonzero diagonal entries gives a factorization $G^{(1)}=(Q_2\ \cdots\ Q_N)^t(Q_2\ \cdots\ Q_N)$ with column vectors spanning $\Omega^d$. Set $Q_1=0$. The formula for $G^{(1)}$ gives $(Q_i-Q_j)^2=R_{ij}^2$. If $d\le2$, adding zero coordinates as needed gives a planar realization.

Assume $d\ge3$. Subtracting the row and column of one point from those of the other three in $C_J$ gives $\det C_J$ as eight times the Gram determinant of their differences from that point. Fix the edge $Q_2-Q_1$. Its square $R_{12}^2$ is nonzero, so its orthogonal complement is nondegenerate. Project $Q_i-Q_1$ for $i\ge3$ onto this complement and denote their Gram matrix by $G^\perp$. The projections span the complement, so $G^\perp$ has rank $d-1$. For distinct $i,j\ge3$ the four-point condition gives
\[
 0=\det C_{\{1,2,i,j\}}
   =8R_{12}^2\bigl(G^\perp_{ii}G^\perp_{jj}-(G^\perp_{ij})^2\bigr).
\]
A zero diagonal entry forces its whole row to vanish. Since $G^\perp$ has positive rank, choose a nonzero diagonal entry. Its Schur complement has rank $d-2>0$, and the displayed identity makes every diagonal entry of the complement zero. A nonzero off-diagonal entry gives an invertible principal two-by-two block there. Restoring the pivot row and column multiplies this determinant by the pivot, giving an invertible principal three-by-three block of $G^\perp$. These three projected vectors and $Q_2-Q_1$ span a nondegenerate four-space. Replacing the projections by the original differences leaves that span unchanged. Relabel the five corresponding points $Q_1,\ldots,Q_5$ and denote the direction space of their affine span by $U$.

\medskip
\noindent\textit{Why there cannot be a sixth point.} Choose any edge among these five points. The projections of the remaining three differences form a basis of its orthogonal complement in $U$. The projected Gram matrix is invertible, so the four-point identity rules out a zero diagonal entry. Thus the edge and the difference to any third point span a nondegenerate plane.

Let $n_i\in U$ be the gradient of the $i$th affine barycentric coordinate of these five points. This coordinate is one at $Q_i$ and zero at the other four points. The coordinates sum to one, so $\sum_{i=1}^5 n_i=0$. The four points opposite $Q_i$ span a three-dimensional face with direction space $n_i^\perp$ in $U$. Its Gram determinant vanishes. Since $U$ is nondegenerate, this means that its normal $n_i$ lies in $n_i^\perp$, so $n_i^2=0$.

For distinct $i,j$ the remaining three vertices form the opposite triangle. Both gradients $n_i,n_j$ are normal to this triangle. Their dot products with the differences from one of its vertices to $Q_i,Q_j$ form the identity matrix. They therefore span the triangle's nondegenerate orthogonal complement in $U$. Since $n_i^2=n_j^2=0$, this gives $c_{ij}=n_i\cdot n_j\ne0$.

If a sixth point exists, project it onto the affine span of the five points and write
\[
 Q_6=\sum_{i=1}^5 t_i Q_i+\xi,\qquad
 \sum_{i=1}^5 t_i=1,\qquad \xi\perp U.
\]
For each $i\ne j$ in $\{1,\ldots,5\}$, take a vertex $Q_k$ of the opposite triangle. The component of $Q_6-Q_k$ orthogonal to its direction space is
\[
 \xi+\frac{t_jn_i+t_in_j}{c_{ij}}.
\]
Indeed, both $Q_6-Q_k$ and the displayed vector have inner products $t_i,t_j$ with $n_i,n_j$ by the barycentric identities. Their difference lies in $U$ and is orthogonal to both gradients, hence parallel to the triangle. Adding $Q_6$ to the triangle multiplies its nonzero Gram determinant by the square of this vector. That square must vanish by the four-point condition. Using $n_i^2=n_j^2=0$ gives
\[
 \xi^2 c_{ij}+2t_it_j=0\qquad (i\ne j).
\]
Since $\sum_{j\ne i}c_{ij}=n_i\cdot(-n_i)=0$, summing over $j\ne i$ gives $2t_i(1-t_i)=0$. Thus each $t_i$ is zero or one, and their sum is one. For the unique $i$ with $t_i=1$, any pair equation with $j\ne i$ gives $\xi^2=0$. Hence $R_{6i}^2=(Q_6-Q_i)^2=\xi^2=0$, contrary to $R_{6i}\ne0$.

\medskip
\noindent\textit{Excluding the five-point case.} We must have $N=5$. For every $i$ the four differences from $Q_i$ form a basis of $U$, so $G^{(i)}$ is invertible. Since $R_{jk}^2-R_{ik}^2-R_{ij}^2=-2G^{(i)}_{jk}$, the nonsymmetric equations for this $i$ read
\[
 G^{(i)}\bigl(m_k(R_{ik}^{-3}-1)\bigr)_{k\ne i}=0.
\]
As each $m_k$ is nonzero, $R_{ik}^3=1$ for all $i\ne k$. Thus each $C_J$ has entries in $\Z[\omega]$ for a primitive cube root of unity $\omega$. Since $1+\omega+\omega^2=0$, reducing modulo $1-\omega$ gives $\mathbb F_3$ and sends every cube root of unity to one. The resulting five-by-five matrix has zeros on the diagonal and ones elsewhere. The integer matrix with these entries has eigenvalues $4,-1,-1,-1,-1$. Its determinant reduces to $4\equiv1\pmod3$, contradicting $\det C_J=0$.
\end{proof}

\Needspace{9\baselineskip}
\subsubsection*{Changing the normalization}
Assume now that $m_0\ne0$. By the claim, every distance solution has a planar realization with centre of mass at the origin. We apply the criterion of Albouy and Chenciner \cite[Proposition~2.15(ii)]{AC} to the Gram matrix form of the nonsymmetric equations above. The kernel identity in their proof remains valid over $\Omega$. Indeed, for fixed $i$, the vectors $Q_i-Q_k$ with $k\ne i$ span either the plane or a nondegenerate line, since $R_{ik}^2\ne0$. Thus the matrix with these columns and its Gram matrix $G^{(i)}$ have the same kernel. The nonsymmetric equations are therefore equivalent to
\[
 \sum_{k\ne i}m_k\frac{Q_i-Q_k}{R_{ik}^3}
 =\sum_{k\ne i}m_k(Q_i-Q_k)=m_0Q_i
 \qquad(1\le i\le N).
\]

Fix $\alpha\in\Omega$ with $\alpha^3=1/m_0$. With $Q_i=\alpha q_i$ and $R_{ij}=\alpha r_{ij}$, division by $\alpha m_0$ gives the force equations in \eqref{eq:force}. Every planar configuration satisfies the four-point equations, and the rotation normalization in Section~\ref{sec:mass} preserves the distances. Thus $(z,w,r)\mapsto\alpha r$ maps $\mathcal C_m(\Omega)$ onto the distance solutions. Each has at most two preimages by Section~\ref{subsec:curve-valuation}.

It follows that the distance system has only finitely many solutions on the open sets of Theorem~\ref{thm:main} and Corollaries~\ref{cor:common} and~\ref{cor:prescribed}. For masses in any field $K$ of characteristic zero with $\mathfrak m P_N\ne0$, take $\Omega=\overline K$. The finite set of solutions over $\overline K$ contains all those over $K$.

\Needspace{13\baselineskip}
\section*{Acknowledgements}
\begin{sloppypar}
The first named author is partially supported by the National Key Research and Development Program of China (NKPs) [Grant Number 2024YFA1013201], the Natural Science Foundation of Chongqing (NSFCQ) [Grant Number \mbox{CSTB2024NSCQ-LZX0040}], and the Special Project of Chongqing Municipal Science and Technology Bureau [Grant Number 2025CCZ015].

\par\bigskip
\par\nobreak\smallskip
\noindent\textbf{Use of AI.} This work was carried out in collaboration with OpenAI’s Codex. The authors set the direction of the research and took the lead in developing the main mathematical ideas and proofs. Codex assisted in analyzing the mathematical arguments, refining the exposition and notation, checking references, and preparing and typesetting the manuscript. The authors take full responsibility for the content of this paper.
\end{sloppypar}


\end{document}